\documentclass[a4paper,12pt,reqno]{amsart}
\usepackage{a4wide}
\usepackage{amsmath}
\usepackage{amssymb}
\usepackage{amsthm}
\usepackage{latexsym}
\usepackage{graphicx}
\usepackage[english]{babel}

     \newtheorem{thm}{Theorem}[section]
     \newtheorem{theorem}[thm]{Theorem}
     \newtheorem{lemma}[thm]{Lemma}
     \newtheorem{proposition}[thm]{Proposition}
     \newtheorem{corollary}[thm]{Corollary}
     \theoremstyle{definition}

     \newtheorem{example}[thm]{Example}

\def\depth{\operatorname{depth}}
\def\sdepth{\operatorname{sdepth}}

\def\slength{\operatorname{slength}}
\def\hlength{\operatorname{hlength}}

\def\hdepth{\operatorname{hdepth}}
\newcommand{\Zng}{$\mathbb Z^r$-graded $S$-module}

\begin{document}
\selectlanguage{english}
\frenchspacing
\numberwithin{equation}{section}

\title[On the Hilbert length of graded modules]{On the Hilbert length of graded modules}

\author[Mircea Cimpoea\c s]{Mircea Cimpoea\c s$^1$}
\date{}



\footnotetext[1]{ \emph{Mircea Cimpoea\c s}, National University of Science and Technology Politehnica Bucharest, Faculty of
Applied Sciences, %Department of Mathematical Methods and Models, 
Bucharest, 060042, Romania and Simion Stoilow Institute of Mathematics, Research unit 5, P.O.Box 1-764,
Bucharest 014700, Romania, E-mail: mircea.cimpoeas@upb.ro,\;mircea.cimpoeas@imar.ro}

\begin{abstract}
 Let $S=K[x_1,\ldots,x_r]$ be the ring of polynomials in $r$ variables over an arbitrary field $K$. 
		 Given a finitely generated graded $S$-module $M$, its Hilbert length, denoted by $\hlength(M)$, is the minimal length of a 
		 Hilbert decomposition of $M$. %We prove several results regarding this new invariant: 

     We prove that $\hlength(M)$ is the minimum over an infinite family of linear integral programs, 
     defined in terms of the coefficients of the numerator of the Hilbert series of $M$. We show that 
		 $\hlength(M)\geq e(M)$, where $e(M)$ is the multiplicity of $M$, and the equality holds if and only if 
		 $\hdepth(M)=\dim(M)$. Also, we compute the Hilbert length of $M=S/I$, where $I$ is a monomial complete intersection.
\end{abstract}

\maketitle

\section{Introduction}

Let $K$ be a field and $S=K[x_1,\ldots,x_r]$ the polynomial ring over $K$. 
Let $M$ be a \Zng. A Stanley decomposition of $M$ is a direct sum 
$$\mathcal D: M = \bigoplus_{i=1}^s m_i K[Z_i],$$ as $K$-vector spaces, 
where $m_i\in M$ are multihomogeneous, $Z_i\subset\{x_1,\ldots,x_r\}$, such that $m_i K[Z_i]$ is a free $K[Z_i]$-module; $m_iK[Z_i]$ is
called a Stanley subspace of $M$. We call the Stanley length of $\mathcal D$, the number $\slength(\mathcal D):=s$.
Also, we call the Stanley depth of $\mathcal D$, the number $\sdepth(\mathcal D):=\min\limits_{i=1}^s |Z_i|$.
The Stanley depth of $M$ is
$$\sdepth(M)=\max\{\sdepth(\mathcal D)\;:\;\mathcal D\text{ is a Stanley decomposition of }M\}.$$
In \cite{lucrare}, we defined the Stanley length of $M$, to be the number
$$\slength(M)=\min\{\slength(\mathcal D)\;:\;\mathcal D\text{ is a Stanley decomposition of }M\}.$$
Now, we consider the standard grading on $S$.
Let $M$ be a finitely generated graded $S$-module, that is $M=\bigoplus_{j\in\mathbb Z}M_j$.
The Hilbert function of $M$ is 
$$H(M,-):\mathbb Z\to\mathbb N,\;H(M,j)=\dim_K M_j.$$
The Hilbert series of $M$ is 
$$H_M(t)=\sum_{j\in \mathbb Z} H(M,j)t^j.$$
According to the Hilbert-Serre theorem, the Hilbert series of $M$ has the form
$$H_M(t)=\frac{h_M(t)}{(1-t)^d},\text{ where }h_M(t)\in \mathbb Z[t,t^{-1}]\text{ with }h_M(1)\neq 0\text{ and }d=\dim(M),$$
is the Krull dimension of $M$; see for instance \cite[Theorem 5.1.4]{vila}.

In \cite{uli}, Uliczka introduced a new invariant associated to $M$, called Hilbert depth. 
More precisely, the Hilbert depth of $M$, denoted by $\hdepth(M)$, is the maximal depth of a finitely generated graded $S$-module 
$N$ with the same Hilbert series as $M$; see \cite[Definition 3.1]{uli}. In particular, it holds that
$$\depth(M)\leq \hdepth(M).$$
He also proved in \cite[Theorem~3.2]{uli} that
$$\hdepth(M)=\max\{r\;:\;(1-t)^rH_M(t)\text{ is non-negative }\}.$$
An immediate consequence is that 
$$\hdepth(M)\leq \dim(M).$$
A Hilbert decomposition of the Hilbert series $H_M(t)$ is a decomposition 
$$\mathcal H: H_M(t)=\sum_{i=1}^s \frac{t^{a_i}}{(1-t)^{b_i}},$$
where $a_i$ are integers and $b_i$ are nonnegative integers, such that $b_i\leq d=\dim(M)$ for all $1\leq i\leq s$.
The existence of a Hilbert decomposition for $H_M(t)$ is guaranteed by \cite[Theorem 2.1]{uli}.

The Hilbert depth of $\mathcal H$ is 
$$\hdepth(\mathcal H)=\min\{b_i\;:\;1\leq i\leq s\}.$$
We call the Hilbert length of $\mathcal H$ to be $$\hlength(\mathcal H):=s.$$
We define the Hilbert length of $M$, to be
$$\hlength(M)=\min\{\hlength(\mathcal H)\;:\;\mathcal H\text{ is a Hilbert decomposition of }M\}.$$
Bruns, Krattenthaler and Uliczka \cite{bruns} proved that 
$$\hdepth(M)=\max\{ \hdepth(\mathcal H)\;:\;\mathcal H\text{ is a Hilbert decomposition of }M\}.$$
Also, they noted that if $M$ is a \Zng\;and 
$$\mathcal D: M = \bigoplus_{i=1}^s m_i K[Z_i],$$ is a Stanley decomposition of $M$, then
$$\mathcal H: H_M(t)=\sum_{i=1}^s \frac{t^{a_i}}{(1-t)^{b_i}},$$ 
is a Hilbert decomposition of $M$, regarded now as a graded $S$-module,
where $a_i=\deg(m_i)$ and $b_i=|Z_i|$, for all $1\leq i\leq s$. 
This implies immediately that
$$\hdepth(M)\geq \sdepth(M).$$
Also, since a Stanley decomposition of a finitely generated multigraded $S$-module $M$ induces a 
Hilbert decomposition of $H_M(t)$ of the same length,
it follows that $$\hlength(M)\leq \slength(M).$$
For further details on the Stanley depth and Hilbert depth invariants, we refer the reader to \cite{her}.

In Proposition \ref{p1}, we prove that given $0\to U \to M \to N \to 0$, a short exact sequence of finitely generated graded $S$-modules, we have 
that $$\hlength(M) \leq \hlength(U) + \hlength(N).$$
In Theorem \ref{t0}, we prove that, given a finitely generated $S$-module $M$, its Hilbert length is the minimum of an infinite family
of linear integral programs, whose conditions depend on the coefficients of the polynomial $h_M(t)$. In particular, we deduce 
that $\hlength(M)\geq e(M)$, where $e(M)=h_M(1)$ is the
multiplicity of $M$. In Corollary \ref{ob1} we tackle the case $\dim(M)=0$ and $\hdepth(M)=0$.

Using this characterization, in Theorem \ref{t1}, we show that $\hlength(M)=e(M)$ if and only if $\hdepth(M)=\dim(M)$.
In particular, the equality $\hlength(M)=e(M)$ holds for a Cohen-Macaulay finitely generated $S$-module $M$.

In Proposition \ref{ideal}, we prove that if $I\subset S$ is a monomial ideal, minimally generated by $m$ monomials of degree $d$, 
then $\hlength(I)\geq m$. In Example \ref{contra}, we note that we may have $\hlength(I)<m$, if $I$ is minimally generated by $m$ 
monomials of different degrees. As usual, given a monomial ideal $I\subset S$, we denote by $G(I)$, the set of minimal monomial generators of $I$.
In Theorem \ref{theos}, we show that if $I$ is a monomial complete intersection with $G(I)=\{u_1,\ldots,u_m\}$ and $d_i=\deg(u_i)$, 
$1\leq i\leq m$, then $$\hlength(S/I)=\slength(S/I)=d_1d_2\cdots d_m.$$

%\newpage
\section{Main results}

First, we prove the following result:

\begin{proposition}\label{p1}
Let $0\to U \to M \to N \to 0$ be a short exact sequence of finitely generated graded $S$-modules. Then
$$\hlength(M) \leq \hlength(U) + \hlength(N).$$
(We use the convention $\hlength(0)=0$.)
\end{proposition}

\begin{proof}
Since $H_M(t)=H_U(t)+H_N(t)$,
concatenating Hilbert decomposition of $U$ and $N$ gives a Hilbert decomposition of $M$, noting that
$\dim(U),\dim(N)\leq \dim(M)$.
\end{proof}

Now, let $M$ be a non-zero finitely generated graded $S$-module with the Hilbert series $H_M(t)=\frac{h_M(t)}{(1-t)^d}$, where $d=\dim(M)$.
According to \cite[Proposition 4.1.9]{bh}, the multiplicity of $M$ is 
$$e(M)=h_M(1)>0.$$
If $e\in\mathbb Z$ is an integer, then 
$$M(-e)=\bigoplus_{j\in\mathbb Z}M(-e)_{j}=\bigoplus_{j\in\mathbb Z}M_{-e+j},$$ 
is called the $e$-shifted module associated to $M$. 

\begin{lemma}\label{shift}
With the above notations, we have:
\begin{enumerate}
\item[(1)] $\hlength(M(-e))=\hlength(M)$.
\item[(2)] $\hdepth(M(-e))=\hdepth(M)$.
\item[(3)] $e(M(-e))=e(M)$.
\end{enumerate}
\end{lemma}

\begin{proof}
Note that
$$H_{M(-e)}(t) =\sum_{j\in\mathbb Z} \dim_K M_{j-e} t^j =
 t^e \sum_{j\in\mathbb Z} \dim_K M_{j-e} t^{j-e} = t^eH_{M}(t).$$
 Hence $H_{M(-e)}(t) = t^e H_M(t)$. A Hilbert decomposition $$H_M(t)=\sum_{i=1}^s \frac{t^{a_i}}{(1-t)^{b_i}}$$ gives the decomposition
$$H_{M(-e)}(t) = \sum_{i=1}^s \frac{t^{a_i+e}}{(1-t)^{b_i}},$$ and conversely. Hence we get (1) and (2). On the other hand,
we have $h_{M(-e)}(t)=t^eh_M(t)$, hence $$e(M(-e))=h_{M(-e)}(1)=h_M(1)=e(M),$$
which is (3).
\end{proof}

Using Lemma \ref{shift}, for convenience, in the following we assume that 
$$H_M(t) = \frac{h_0+h_1t+\cdots+h_{n_0}t^{n_0}}{(1-t)^d},\text{ where }h_i\in\mathbb Z,\text{ and }h_{n_0}\neq 0.$$
Indeed, as $M\neq 0$ is finitely generated, then $M_{j}=0$ for $j\ll 0$. Let $m_0$ be the smallest degree such that $M_{m_0}\neq 0$, and
replace $M$ by $M(-m_0)$.

For $j>n_0$ we set $h_j:=0$. Hence, if $n\geq \max\{d,n_0\}$ then 
$$H_M(t) = \frac{h_0+h_1t+\cdots+h_{n}t^{n}}{(1-t)^d}.$$
In order to find a Hilbert decomposition of $M$, one has to write $H_M(t)$ as
\begin{equation}\label{artdeco}
H_M(t)=\frac{a_0+a_1t+\cdots+a_nt^n}{(1-t)^d}+\frac{b_{10}+b_{11}t+\cdots+b_{1,n-1}t^{n-1}}{(1-t)^{d-1}} + \cdots + 
         \frac{b_{d0}+b_{d1}t+\cdots+b_{d,n-d}t^{n-d}}{(1-t)^0},
\end{equation}				
where $a_j\geq 0$, $0\leq j\leq n$, and $b_{ij}\geq 0$, $1\leq i\leq d$, $0\leq j\leq n-i$. When $d=0$, the summands involving $b_{ij}$'s are absent
from \eqref{artdeco}.

Note that \eqref{artdeco} gives a Hilbert decomposition of $H_M(t)$, where the terms are grouped according to the values
of $a_j$'s and $b_{ij}$'s. Therefore, with the above notation, the Hilbert length of $M$ is
\begin{equation}\label{min}
\hlength(M)=\min\{\sum_{j=0}^n a_j + \sum_{i=1}^d\sum_{j=0}^{n-i} b_{ij} \},
\end{equation}
where the minimum is taken over all the non-negative integers $n\geq \max\{d,n_0\}$, $a_j$'s and $b_{ij}$'s for which $H_M(t)$ has
the decomposition \eqref{artdeco}. 

Note that \eqref{artdeco} is equivalent to
\begin{equation}\label{mini}
 h_M(t) = a_0+a_1t+\cdots+a_nt^n + \sum_{i=1}^d (b_{i0}+b_{i1}t+\cdots+b_{i,n-i}t^{n-i})(1-t)^i.
\end{equation}
Now, we can prove our first main result:

\begin{theorem}\label{t0}
With the above notation, we have
$$\hlength(M)=e(M)+\min\{ \sum_{i=1}^d\sum_{j=0}^{n-i} b_{ij} \},$$
where the minimum is taken over all $n\geq \max\{d,n_0\}$ and all admissible
$b_{ij}$'s that are subject to conditions:
\begin{equation}\label{ilp}
\begin{split}
% & \min\{ \sum_{i=1}^d\sum_{j=0}^{n-d} b_{ij} \} \\
& \sum_{i=1}^d \sum_{\ell=0}^{\min\{i,j\}} (-1)^{\ell}\binom{i}{\ell} b_{i,j-\ell} \leq h_j,\; 0\leq j\leq n.\\
& b_{ij}\geq 0,\; 1\leq i\leq d,\;0\leq j\leq n-i,\text{ and }b_{i,k}:=0\text{ for }k<0\text{ or }k>n-i.
\end{split}
\end{equation}
\end{theorem}

\begin{proof}
Since $a_j\geq 0$, from \eqref{mini} it follows that
$$ \sum_{i=1}^d \sum_{\ell=0}^{\min\{i,j\}} (-1)^{\ell}\binom{i}{\ell} b_{i,j-\ell} \leq h_j\text{ for all }0\leq j\leq n.$$
Evaluating $h_M(t)$, in \eqref{mini}, every term $(1-t)^i$, $i\geq 1$, vanishes at $t=1$, so
$$e(M)=h_M(1)=a_0+a_1+\cdots+a_n.$$
Now, by applying \eqref{min}, it follows that a Hilbert decomposition $\mathcal H$ of $H_M(t)$ gives $b_{ij}$ satisfying \eqref{ilp} and 
$$\hlength(\mathcal H) = e(M)+\sum_{i=1}^d\sum_{j=0}^{n-i} b_{ij}.$$
Conversely, given $b_{ij}\geq 0$ satisfying (4), we define
$$a_j=h_j - \sum_{i=1}^d \sum_{\ell=0}^{\min\{i,j\}} (-1)^{\ell}\binom{i}{\ell} b_{i,j-\ell},\;\text{ for }0\leq j\leq n.$$
Then \eqref{mini} holds by construction, giving a Hilbert decomposition of length $e(M)+\sum\limits_{i=1}^d\sum\limits_{j=0}^{n-i} b_{ij}$.
\end{proof}

With the above notations, we have that:

\begin{theorem}\label{t1}
Let $M$ be a finitely generated graded $S$-module. Then:
\begin{enumerate}
\item[(1)] $\hlength(M)\geq e(M)$.
\item[(2)] $\hdepth(M)=\dim(M)$ if and only if $\hlength(M)=e(M)$.
\item[(3)] If $M$ is Cohen-Macaulay, then $\hlength(M)=e(M)$.
\end{enumerate}
\end{theorem}

\begin{proof}
(1) % According to Lemma \ref{shift}, we may assume that $H_M(t) = \frac{h_M(t)}{(1-t)^d}$ with $h_M(t)=h_0+h_1t+\cdots+h_nt^n$ for $n\geq d$. 
    It follows immediately from Theorem \ref{t0}.
		
    %Taking $t=0$ in \eqref{mini}, it follows that 
		%\begin{equation}\label{obi}
		%e(M)=h_M(0)=a_0+a_1+\cdots+a_n.
		%\end{equation}
		%Now, the conclusion follows from \eqref{min}.
		
(2) By Uliczka's Theorem, $\operatorname{hdepth}(M) = \dim(M) = d$ if and only if $(1-t)^d H_M(t) = h_M(t)$ has non-negative coefficients, i.e., $h_j \ge 0$ for all $j$. If all $h_j \ge 0$, taking all $b_{ij} = 0$ gives $a_j = h_j$, so 
      $$\operatorname{hlength}(M) = \sum\limits_{j=0}^n h_j = h_M(1) = e(M),$$
			where $n\geq \max\{n_0,d\}$ and $h_j=0$ for $j>n_0$.
			
      Conversely, if $\operatorname{hlength}(M) = e(M)$, then $\min \sum b_{ij} = 0$, forcing all $b_{ij} = 0$, whence $h_j = a_j \ge 0$ for all $j$, which by Uliczka's Theorem implies $\operatorname{hdepth}(M) = d$.
  
(3) We have that $\depth(M)\leq \hdepth(M)\leq \dim(M)$. If $M$ is Cohen-Macaulay, i.e. $\depth(M)=\dim(M)$, then $\hdepth(M)=\dim(M)$ and
    the conclusion follows from (2).
\end{proof}

\begin{corollary}\label{ob1}
Let $M$ be a graded $S$-module with $\dim(M)=1$ and $\hdepth(M)=0$. We assume that $h_M(t)=h_0+h_1t+\cdots+h_nt^n$, where 
$n\geq 1$ is fixed. Then:
$$\hlength(M)\leq e(M)+b_0+\cdots+b_{n-1},$$
where $b_{n-1}=\max\{0,-h_n\}$ and $b_{j}=\max\{0,b_{j+1}-h_{j+1}\}$, $j=n-2,\ldots,0$, provided that $b_0\leq h_0$.
\end{corollary}

\begin{proof}
 We denote $b_j = b_{1j}$ for $0\leq j\leq n-1$. Thus, the conditions \eqref{ilp} become
\begin{equation}\label{ilp2}
 b_0 \leq h_0,\;
 b_1-b_0 \leq h_1,\; \ldots, b_{n-1}-b_{n-2} \leq h_{n-1},\; -b_{n-1} \leq h_n,
\end{equation}
where $b_j\geq 0$ for $0\leq j\leq n-1$. Provided that \eqref{ilp2} is satisfied by
some $b_0,\ldots,b_{n-1}\geq 0$, according to Theorem \ref{t0}, it follows that
\begin{align*}
\hlength(M)&\leq e(M)+ b_{0}+b_1+\cdots+b_{n-1}.
\end{align*}
Using the greedy approach, we let 
$$b_{n-1}=\max\{0,-h_n\}\text{ and }b_{j}=\max\{0,b_{j+1}-h_{j+1}\},\text{ for }j=n-2,\ldots,0,$$ 
the conditions \eqref{ilp2} are satisfied if and only if $b_0\leq h_0$ (for the greedy choice), which is the feasibility condition.
\end{proof}

\begin{lemma}\label{lem}
Let $M$ be a finitely generated $S$-module with its Hilbert series $H_M(t)=mt^a+$ terms of higher degrees. Then $\hlength(M)\geq m$.
\end{lemma}

\begin{proof}
Since $H_M(t)=mt^a+\mathcal O(t^{a+1})$, in any decomposition:
$$\mathcal H:\;H_M(t) = \sum_{i=1}^s \frac{t^{a_i}}{(1-t)^{b_i}},$$
all $a_i$ must be at least $a$, and at least $m$ of them must equal $a$, because each term with $a_i=a$ contributes exactly one to the coefficient of $t^a$, terms with $a_i>a$ contribute nothing to that coefficient, and terms with $a_i<a$ are impossible by non-negativity and the vanishing of $H_M(t)$ below degree $a$.
\end{proof}

\begin{proposition}\label{ideal}
Let $I\subset S$ be a monomial ideal, minimally generated by $m$ monomials of degree $a$. Then $\hlength(I)\geq m$.
\end{proposition}

\begin{proof}
Note that $H(I,a)=\dim_K I_a=m$, because the minimal monomial generators are distinct monomials of degree $a$ forming a basis of $I_a$.
Also, $H(I,j)=0$ for $j<a$. Hence, the Hilbert series of $I$ has the form $H_I(t)=mt^a + $ terms of higher degrees.
The conclusion follows from Lemma \ref{lem}.
\end{proof}

The following example shows that if $I$ is a monomial ideal which is not generated in the same degree, 
$\hlength(I)$ can be smaller than $|G(I)|$, while, $\slength(I)$ is always greater or equal to $|G(I)|$; 
see \cite[Proposition 2.2]{lucrare}.

\begin{example}\label{contra}
Let $I=(xz,yz,z^2,x^2y)\subset K[x,y,z]$. By straightforward computations, we have
$$H_{I}(t)=\frac{3t^2-2t^3}{(1-t)^3} =  \frac{t^2}{(1-t)^3} + \frac{2t^2}{(1-t)^2},$$
which implies $\hlength(I)\leq 3$. On the other hand, as $H_I(t) = 3t^2 + $ terms with higher degrees, from Lemma \ref{lem}
it follows that $\hlength(I)=3<|G(I)|=4$.
\end{example}

\begin{theorem}\label{theos}
Let $I\subset S$ be a monomial complete intersection with $G(I)=\{u_1,\ldots,u_m\}$. Let $d_i=\deg(u_i)$ for $1\leq i\leq m$. Then:
$$\hlength(S/I)=\slength(S/I)=d_1d_2\cdots d_m.$$
\end{theorem}

\begin{proof}
Since $I$ is a monomial complete intersection, we have
$$ H_{S/I}(t) = \frac{(1-t^{d_1})\cdots (1-t^{d_m})}{(1-t)^n}= \frac{(1+t+\cdots+t^{d_1-1})\cdots (1+t+\cdots+t^{d_m-1})}{(1-t)^{n-m}},$$
and therefore $h_{S/I}(t)=(1+t+\cdots+t^{d_1-1})\cdots (1+t+\cdots+t^{d_m-1})$. From Theorem \ref{t1}(3), it follows that
$$\hlength(S/I) = e(S/I)= h_{S/I}(1)=d_1\cdots d_m.$$
We consider the monomial (irreducible) ideal $J=(y_1^{d_1},y_2^{d_2},\ldots,y_m^{d_m})\subset S'=K[y_1,\ldots,y_m]$.
Note that $S'/J$ has the Stanley decomposition:
$$\mathcal D'\;:\;S'/J=\bigoplus_{0\leq i_j\leq d_j-1,\;1\leq j\leq m} K\cdot y_1^{i_1}\cdots y_m^{i_m}.$$
Hence, $$\slength(S'/J)\leq d_1d_2\cdots d_m.$$
On the other hand, $I$ is obtained from $J$ as the endpoint of a sequence of partial polarizations. Indeed, a monomial complete intersection has pairwise coprime
generators, so their variable supports are disjoint. Hence, from \cite[Theorem 2.14]{lucrare},
it follows that $\slength(S/I)\leq \slength(S'/J).$

Since $\slength(S/I)\geq \hlength(S/I)$, from all the above it follows that
$$d_1d_2\cdots d_m \geq \slength(S'/J) \geq \slength(S/I) \geq \hlength(S/I) = d_1d_2\cdots d_m,$$
and, therefore, we get the required result.
\end{proof}

\subsection*{Data availability}

Data sharing not applicable to this article as no datasets were generated or analyzed during the current study.

\subsection*{Conflict of interest}

The author has no relevant financial or non-financial interests to disclose.


\begin{thebibliography}{}


\bibitem{bh} W.\ Bruns, J.\ Herzog, \emph{Cohen-Macaulay rings}, Second Edition, Cambridge, 1998.

\bibitem{bruns} W.\ Bruns, C.\ Krattenthaler, J.\ Uliczka,  \emph{Stanley decompositions and Hilbert depth in the Koszul complex}, 
                J. Commut. Algebra \textbf{2(3)} (2010), 327--357.

\bibitem{lucrare} M.\ Cimpoea\c s, \emph{On the Stanley length of monomial ideals}, Le Matematiche \textbf{81(2)} (2026), 325--351.


\bibitem{her} J. Herzog, \emph{A survey on Stanley depth}, In: Monomial Ideals, Computations and Applications, Lecture Notes in Mathematics, Springer, 2013, 3--45.

\bibitem{uli} J.\ Uliczka, \emph{Remarks on Hilbert series of graded modules over polynomial rings}, Manuscr. math. \textbf{132} (2010),
              159--168.
							
\bibitem{vila} R.\ H.\ Villarreal, \emph{Monomial algebras}, Second edition, CRC Press, 2015.

\end{thebibliography}
\end{document}